\documentclass[runningheads]{llncs}
\usepackage[T1]{fontenc}
\usepackage{newtxtext}       %
\usepackage[varvw]{newtxmath}       

\usepackage{graphicx}
\usepackage{xcolor} 
\usepackage[all,cmtip]{xy}
\begin{document}
\title{Norms on Multiparameter Persistence Modules with Applications to Morphological Image Analysis}
\titlerunning{Norms on Multiparameter Persistence Modules}
%
\author{Kun-Siang Yu\inst{1} \orcidID{0009-0003-8044-4719} \and
Kaitlin Keegan\inst{2} \orcidID{0000-0002-1241-2681} \and
Chuan-Shen Hu\inst{1} \orcidID{0000-0002-4476-7866}}

\authorrunning{K.-S. Yu et al.}
%
\institute{Department of Applied Mathematics, National University of Kaohsiung, \\ 700, Kaohsiung University Rd., Nanzih District, 81148 Kaohsiung, Taiwan \\
\email{l1873490@gmail.com, chuanshenhu1@nuk.edu.tw}
\and
Department of Geological Sciences and Engineering, University of Nevada, Reno, \\
1664 N. Virginia Street, Reno, NV 89557, United States \\ 
\email{kkeegan@unr.edu}
}
\maketitle              
\begin{abstract}
Persistent homology provides an algebraic framework for characterizing topological changes along filtrations. Although sublevel-set filtrations naturally arise from pixel intensities in digital images, the resulting persistence information does not explicitly represent the shapes, sizes, and spatial locations of the corresponding topological structures. In this paper, we investigate the relationship between mathematical morphology and multiparameter persistent homology by combining intensity thresholding and morphological operations to construct bifiltrations of digital images and studying the associated persistence modules. We introduce a framework for defining norms and pseudonorms on vector spaces within persistence modules, providing a means of characterizing the persistence of individual algebraic elements across filtration parameters. This framework connects the algebraic structure of persistence modules with the geometric information encoded by morphological operations. We further apply it to firn image data, showing how morphological and topological information can be integrated into a unified approach to digital image analysis.

\end{abstract}
 
\section{Introduction}

The geometric and topological structures of digital images and signals provide valuable information for understanding their spatial organization and patterns.
In topological data analysis (TDA), sublevel-set filtrations capture changes in topological features, such as connected components and holes, as the threshold increases for pixel intensities in grayscale images or function values of real-valued functions defined on topological spaces~\cite{bendich2010computing,cohen2007stability}.
Specifically, persistent homology (PH), a central tool in TDA, studies topological changes along a topological filtration (e.g., a sublevel-set filtration) through homology groups and the homomorphisms induced by inclusions between filtration levels (e.g., intensity thresholds), thereby characterizing the lifespans of topological features in terms of their births and deaths~\cite{bendich2010computing,edelsbrunner2002topological,zomorodian2005computing}.

\begin{figure}
\centering
\includegraphics[width=0.9\textwidth]{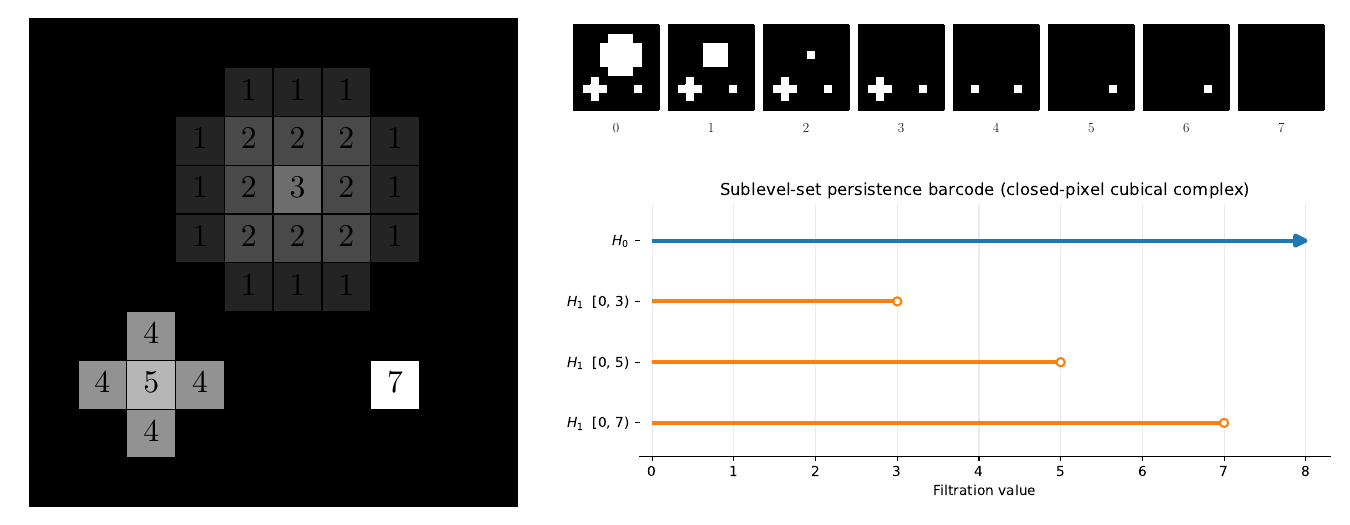}
\Description{The left panel shows a 10-by-10 grayscale image with pixel intensities ranging from 0 to 7. Three holes of different sizes are formed by black pixels. The right panel illustrates the corresponding sublevel-set filtration and persistence barcodes for zero- and one-dimensional homology. The three holes are born at filtration value 0 and die at values 3, 5, and 7, respectively. The smallest hole, consisting of a single pixel, has the longest persistence interval.}
\caption{(Left) A grayscale image defined on a $10 \times 10$ pixel grid. Each pixel is labeled with its intensity value ($0, 1, \ldots, 7$), where $0$ corresponds to black. (Right) The sublevel-set filtration induced by the pixel intensities, together with the corresponding $0$th and $1$st persistence barcodes.} \label{Fig1}
\end{figure}

Although image data naturally yield sublevel-set filtrations based on pixel intensities, the resulting persistent homology (PH) and persistence barcodes (PBs) primarily capture topological changes across intensity thresholds and do not explicitly represent the shapes, sizes, or spatial locations of the corresponding structures. For example, Fig.~\ref{Fig1} illustrates three hole structures born at filtration value $0$. The single-pixel hole has the longest persistence interval $[0,7)$ because of its high pixel intensity, whereas a much larger hole has a shorter interval $[0,3)$ because of its lower pixel intensities. This example highlights that persistence intervals alone do not necessarily reflect the spatial extent of topological structures.

Meanwhile, mathematical morphology provides a complementary approach to analyzing geometric structures in digital images~\cite{heijmans1994MorImgOperators,Najman-Mathematical-Morphology,soille2013}. Inspired by previous studies on morphology-based multiparameter filtrations~\cite{ChungDayHu2022,ChungHuSunTseng2024,Hu2021ICCV,korkmaz2025cumperlay}, we introduce a norm on the initial vector space of a persistence module to characterize the death of homological elements. By combining sublevel-set filtrations with morphological operations, we construct image bifiltrations that capture both pixel intensities and geometric information, including the shapes and sizes of local structures. We further apply this framework to firn microstructures, with preliminary results suggesting its potential for analyzing the spatial distributions of ice and air across firn layers.

The theoretical results in Section~\ref{Subsection: Ultrametric Norm on Persistence Modules} were originally developed as part of the doctoral dissertation of the corresponding author~\cite{Hu_PhD_Dissertation} and have not previously appeared in a peer-reviewed publication (Section~\ref{Subsection: Ultrametric Norm on Persistence Modules}). Building on these results, this paper generalizes the original norm construction (Section~\ref{Subsection: p-Norms on Persistence Modules}) and further refines it for arbitrary vector spaces within persistence modules using submodules (Section~\ref{Subsection: Norms on Arbitrary Va}). Furthermore, we estimate the proposed norms and investigate their geometric interpretations through a bifiltration constructed from erosion and sublevel-set filtrations (Sections~\ref{Morphology-Based Multiparameter Persistence on Digital Images} and~\ref{Subsection: Firn Data Analysis}).

\subsection{Related Work}

Multiparameter persistence, or multiparameter persistent homology, extends classical persistent homology by studying topological features across multiple filtration parameters~\cite{carlsson2009theory}. Its theoretical foundations include the algebraic characterization of persistence modules as multigraded modules, module decompositions, rank invariants, minimal free presentations and resolutions, bigraded Betti numbers, fibered barcodes, and signed measures~\cite{BotnanCrawleyBoevey2020,BotnanOppermannOudot2025,carlsson2009theory,LesnickWright2022}. Several computational tools have been developed based on these theories, including RIVET and mpfree for computing minimal presentations and bigraded Betti numbers, and multipers for computing multiparameter persistence invariants and signed measures \cite{KerberRolle2021,LesnickWright2015,LesnickWright2022,LoiseauxSchreiber2024}. Module approximation methods, such as MMA~\cite{LoiseauxCarriereBlumberg2025}, further provide computational approaches to multiparameter persistence. In this work, we focus on norms on individual elements of persistence modules over $\mathbb{N}^n$ and their geometric interpretations in morphology-based filtrations. Their relationships with existing persistence-theoretic and algebraic constructions are discussed in Section~\ref{sec:discussion}.

\section{Methods}

\subsection{Persistence Modules over $\mathbb{N}^n$}
In this paper, we consider persistence modules in the following setting. For a given positive integer $n \in \mathbb{N}$, any two elements $\mathbf{x} = (x_1, x_2, \ldots, x_n)$ and $\mathbf{y} = (y_1, y_2, \ldots, y_n)$ in $\mathbb{N}^n$ can be compared by defining $\mathbf{x} \leq \mathbf{y}$ if and only if $x_i \leq y_i$ for all $i \in \{1, 2, \ldots, n\}$, making $(\mathbb{N}^n,\leq)$ a partially ordered set, or \emph{poset}. For convenience, the element in $\mathbb{N}^n$ whose components are all $1$ is denoted by $\mathbf{1} = (1, 1, \ldots, 1)$, which is the smallest element in the poset $(\mathbb{N}^n,\leq)$. 

A \emph{persistence module} of vector spaces over $(\mathbb{N}^n,\leq)$ is defined as a functor $\mathcal{V}:(\mathbb{N}^n,\leq)\to\mathbf{Vect}_{\mathbb{F}}$, where $(\mathbb{N}^n,\leq)$ is regarded as a poset category and $\mathbf{Vect}_{\mathbb{F}}$ denotes the category of vector spaces over a field $\mathbb{F}$. In other words, a persistence module $\mathcal{V}$ can be described explicitly by
\begin{itemize}
    \item[(a)] a vector space $\mathcal{V}_{\mathbf{x}}$ over $\mathbb{F}$ for every $\mathbf{x}\in\mathbb{N}^n$, 
    \item[(b)] a linear map $\phi_{\mathbf{x}}^{\mathbf{y}}:\mathcal{V}_{\mathbf{x}}\to\mathcal{V}_{\mathbf{y}}$ for every $\mathbf{x},\mathbf{y}\in\mathbb{N}^n$ with $\mathbf{x}\leq\mathbf{y}$,
\end{itemize}
such that $\phi_{\mathbf{x}}^{\mathbf{x}}$ is the identity map on $\mathcal{V}_{\mathbf{x}}$ for every $\mathbf{x}\in\mathbb{N}^n$, and
\begin{equation*}
\phi_{\mathbf{y}}^{\mathbf{z}}\circ\phi_{\mathbf{x}}^{\mathbf{y}}=\phi_{\mathbf{x}}^{\mathbf{z}}    
\end{equation*}
$\mathbf{x}\leq\mathbf{y}\leq\mathbf{z}$. These linear maps are sometimes denoted by $(\phi_{\mathcal{V}})_{\mathbf{x}}^{\mathbf{y}}$ to emphasize their association with $\mathcal{V}$. We further assume that every vector space $\mathcal{V}_{\mathbf{x}}$ is finite-dimensional and that there exist only finitely many $\mathbf{x}\in\mathbb{N}^n$ such that $\mathcal{V}_{\mathbf{x}}\neq 0$.

For example, consider a two-parameter persistence module $\mathcal{V}$ whose possibly nonzero vector spaces are indexed by the finite subposet $P=\{1,\ldots,m\}\times\{1,\ldots,n\}\subseteq\mathbb{N}^2$. Its linear maps form a commutative grid, in which each square has the form
\begin{equation*}
\xymatrixcolsep{4pc}
\xymatrix{
\mathcal{V}_{(i,j+1)}
\ar[r]^{\phi_{(i,j+1)}^{(i+1,j+1)}}
&
\mathcal{V}_{(i+1,j+1)}
\\
\mathcal{V}_{(i,j)}
\ar[r]_{\phi_{(i,j)}^{(i+1,j)}}
\ar[u]^{\phi_{(i,j)}^{(i,j+1)}}
&
\mathcal{V}_{(i+1,j)}
\ar[u]_{\phi_{(i+1,j)}^{(i+1,j+1)}}
}
\end{equation*}
for $1\leq i<m$ and $1\leq j<n$. All other linear maps are determined by compositions of these maps, and commutativity ensures that the compositions are independent of the chosen paths. We allow some of the vector spaces $\mathcal{V}_{(i,j)}$ in the diagram to be zero. For every $\mathbf{x}\in\mathbb{N}^2$ outside $P$, the corresponding vector space $\mathcal{V}_{\mathbf{x}}$ is taken to be the zero vector space.

In topological data analysis, a particular type of persistence module over $\mathbb{N}^n$, known as $n$\emph{-parameter persistent homology}, can arise naturally from an $\mathbb{N}^n$-indexed collection of filtered topological spaces. Specifically, an $n$\emph{-parameter filtration} is a family $\{X_{\mathbf{x}}\}_{\mathbf{x}\in\mathbb{N}^n}$ of topological spaces
indexed by $\mathbb{N}^n$ such that $X_{\mathbf{x}}$ is a subspace of $X_{\mathbf{y}}$ whenever $\mathbf{x}\leq\mathbf{y}$. By the functoriality of singular homology (see, e.g.,~\cite{munkres2018elements}), for every nonnegative integer $q$, the diagram
\begin{equation*}
\xymatrixcolsep{3pc}
\xymatrix{
H_q(X_\mathbf{y}) \ar[r] & H_q(X_\mathbf{w}) \\
H_q(X_\mathbf{x}) \ar[r] \ar[u] & H_q(X_\mathbf{z}) \ar[u]
}
\end{equation*}
commutes whenever $\mathbf{x}\leq\mathbf{y}\leq\mathbf{w}$ and
$\mathbf{x}\leq\mathbf{z}\leq\mathbf{w}$. Here, $H_q(X)$ denotes the
$q$-th singular homology group of a topological space $X$ with coefficients
in the binary field $\mathbb{F}_2 = \mathbb{Z}/2\mathbb{Z}$, and the arrows denote the
linear transformations induced by the corresponding inclusions. The collection $\{ H_q(X_\mathbf{x}) \}_{\mathbf{x} \in \mathbb{N}^n}$ is, therefore, is an $n$-parameter persistent homology. 

\subsection{Submodules}

To define norms on arbitrary vector spaces in a persistence module over $\mathbb{N}^n$, we introduce the notion of submodules. A \emph{submodule} of a persistence module $\mathcal{V}:(\mathbb{N}^n,\leq)\to\mathbf{Vect}_{\mathbb{F}}$ is a persistence module $\mathcal{W}:(\mathbb{N}^n,\leq)\to\mathbf{Vect}_{\mathbb{F}}$ satisfying the following conditions:
\begin{itemize}
\item[\rm (a)] $\mathcal{W}_{\mathbf{x}}$ is a subspace of $\mathcal{V}_{\mathbf{x}}$ for every $\mathbf{x}\in\mathbb{N}^n$;
\item[\rm (b)] $(\phi_{\mathcal{W}})_{\mathbf{x}}^{\mathbf{y}}(s) = (\phi_{\mathcal{V}})_{\mathbf{x}}^{\mathbf{y}}(s)$ for every $s\in\mathcal{W}_{\mathbf{x}}$ and all $\mathbf{x},\mathbf{y}\in\mathbb{N}^n$ with $\mathbf{x}\leq\mathbf{y}$.
\end{itemize}

In particular, for a persistence module $\mathcal{V}:(\mathbb{N}^n,\leq)\to\mathbf{Vect}_{\mathbb{F}}$ and its submodule $\mathcal{W}:(\mathbb{N}^n,\leq)\to\mathbf{Vect}_{\mathbb{F}}$, the \emph{quotient module} $\mathcal{V}/\mathcal{W}:(\mathbb{N}^n,\leq)\to\mathbf{Vect}_{\mathbb{F}}$ is a persistence module defined as follows:
\begin{itemize}
\item[\rm (a)] $(\mathcal{V}/\mathcal{W})_{\mathbf{x}} = \mathcal{V}_{\mathbf{x}}/\mathcal{W}_{\mathbf{x}}$ for every $\mathbf{x}\in\mathbb{N}^n$;
\item[\rm (b)] $(\phi_{\mathcal{V}/\mathcal{W}})_{\mathbf{x}}^{\mathbf{y}}([s]) = [(\phi_{\mathcal{V}})_{\mathbf{x}}^{\mathbf{y}}(s)]$ for every $s\in\mathcal{V}_{\mathbf{x}}$ and all $\mathbf{x},\mathbf{y}\in\mathbb{N}^n$ with $\mathbf{x}\leq\mathbf{y}$.
\end{itemize}
Here, for every $\mathbf{x}\in\mathbb{N}^n$, the notation $[s]$, with $s\in\mathcal{V}_{\mathbf{x}}$, denotes the equivalence class of $s$ in the quotient space $\mathcal{V}_{\mathbf{x}}/\mathcal{W}_{\mathbf{x}}$. Furthermore, since $\mathcal{W}$ is a submodule of $\mathcal{V}$, we have $(\phi_{\mathcal{V}})_{\mathbf{x}}^{\mathbf{y}}(\mathcal{W}_{\mathbf{x}})\subseteq\mathcal{W}_{\mathbf{y}}$ for all $\mathbf{x}\leq\mathbf{y}$, ensuring that the $\mathbb{F}$-linear maps defined in (b) are well-defined.

\section{Results}

\subsection{Ultrametric Norm on Persistence Modules over $\mathbb{N}^n$}
\label{Subsection: Ultrametric Norm on Persistence Modules}

Given a persistence module $\mathcal{V}:(\mathbb{N}^n,\leq)\to\mathbf{Vect}_{\mathbb{F}}$, a \emph{norm} on the vector space $\mathcal{V}_{\mathbf{1}}$ can be defined as follows. Recall that we assume that $\dim_{\mathbb{F}}\mathcal{V}_{\mathbf{x}}<+\infty$ for all $\mathbf{x}\in\mathbb{N}^n$ and that there exist only finitely many $\mathbf{x}\in\mathbb{N}^n$ such that $\mathcal{V}_{\mathbf{x}}\neq 0$. Note that each $\phi_{\mathbf{1}}^{\mathbf{x}}$ is well-defined since $\mathbf{1}$ is the minimal element of $\mathbb{N}^n$. Then, for every $s\in\mathcal{V}_{\mathbf{1}}$, we define
\begin{equation}
\label{eq:ultrametric-norm}
\lvert s\rvert_\infty = \min \{\, \Vert \mathbf{x} - \mathbf{1} \Vert_\infty \mid \mathbf{x}\in\mathbb{N}^n,\, \phi_{\mathbf{1}}^{\mathbf{x}}(s)=0 \,\}.
\end{equation}
Since $\mathcal{V}_{\mathbf{x}}=0$ for all but finitely many $\mathbf{x}\in\mathbb{N}^n$ and the maps $\phi_{\mathbf{1}}^{\mathbf{x}}$ are $\mathbb{F}$-linear, the set over which the minimum is taken is nonempty. Hence, the minimum exists by the well-ordering property of $\mathbb{N}$. Here, by a \emph{norm} on an $\mathbb{F}$-vector space $V$, we mean a function $\lvert\cdot\rvert:V\to\mathbb{R}_{\geq 0}$ satisfying the following properties: (a) $\lvert v\rvert=0$ if and only if $v=0$, (b) $\lvert v\rvert=\lvert -v\rvert$, and (c) $\lvert v+w\rvert\leq\lvert v\rvert+\lvert w\rvert$. In particular, by defining $d(v,w)=\lvert v-w\rvert$, any norm on an $\mathbb{F}$-vector space $V$ induces a metric on $V$, thereby giving rise to the associated metric space $(V,d)$.

\begin{proposition}
\label{prop:ultrametric-norm}
The function $\lvert\cdot\rvert_\infty:\mathcal{V}_{\mathbf{1}}\to\mathbb{R}_{\geq 0}$ defined in~\eqref{eq:ultrametric-norm} is a norm on $\mathcal{V}_{\mathbf{1}}$.
\end{proposition}
\begin{proof}
For (a), we observe that $\phi_{\mathbf{1}}^{\mathbf{x}}(0)=0$ for every $\mathbf{x}\in\mathbb{N}^n$. In particular, by taking $\mathbf{x}=\mathbf{1}$, we obtain $\lvert 0\rvert_\infty=0$. Conversely, for every $s\in\mathcal{V}_{\mathbf{1}}$, there exists some $\mathbf{a}\in\mathbb{N}^n$ such that $\phi_{\mathbf{1}}^{\mathbf{a}}(s)=0$ and $\lvert s\rvert_\infty=\Vert\mathbf{a}-\mathbf{1}\Vert_\infty$. If $\lvert s\rvert_\infty=0$, then $\Vert\mathbf{a}-\mathbf{1}\Vert_\infty=0$, and hence $\mathbf{a}=\mathbf{1}$. Since $\phi_{\mathbf{1}}^{\mathbf{1}}$ is the identity map on $\mathcal{V}_{\mathbf{1}}$, it follows that $s=\phi_{\mathbf{1}}^{\mathbf{1}}(s)=0$. Therefore, $\lvert s\rvert_\infty=0$ if and only if $s=0$.

For (b), we observe that $\phi_{\mathbf{1}}^{\mathbf{x}}(-s)=-\phi_{\mathbf{1}}^{\mathbf{x}}(s)$ for every $\mathbf{x}\in\mathbb{N}^n$ and $s\in\mathcal{V}_{\mathbf{1}}$. Therefore, for every $\mathbf{x}\in\mathbb{N}^n$ and $s\in\mathcal{V}_{\mathbf{1}}$, we have $\phi_{\mathbf{1}}^{\mathbf{x}}(s)=0$ if and only if $\phi_{\mathbf{1}}^{\mathbf{x}}(-s)=0$. It follows that $\lvert s\rvert_\infty=\lvert -s\rvert_\infty$ for every $s\in\mathcal{V}_{\mathbf{1}}$.

For (c), let $s$ and $t$ be elements of $\mathcal{V}_{\mathbf{1}}$. Let $\mathbf{a}$ and $\mathbf{b}$ be vectors in $\mathbb{N}^n$ such that $\phi_{\mathbf{1}}^{\mathbf{a}}(s)=0$, $\phi_{\mathbf{1}}^{\mathbf{b}}(t)=0$, $\lvert s\rvert_\infty=\Vert\mathbf{a}-\mathbf{1}\Vert_\infty$, and $\lvert t\rvert_\infty=\Vert\mathbf{b}-\mathbf{1}\Vert_\infty$. Write $\mathbf{a}=(a_1,\ldots,a_n)$ and $\mathbf{b}=(b_1,\ldots,b_n)$, and set
\begin{equation*}
\mathbf{c}=(c_1,c_2,\ldots,c_n) = (\max\{a_1,b_1\},\max\{a_2,b_2\},\ldots,\max\{a_n,b_n\}).
\end{equation*}
Note that $\Vert\mathbf{c}-\mathbf{1}\Vert_\infty\leq\max\{\Vert\mathbf{a}-\mathbf{1}\Vert_\infty,\Vert\mathbf{b}-\mathbf{1}\Vert_\infty\} = \max\{\lvert s\rvert_\infty,\lvert t\rvert_\infty\}$. Since $\mathbf{a},\mathbf{b}\leq\mathbf{c}$,
\begin{equation*}
\phi_{\mathbf{1}}^{\mathbf{c}}(s+t) = \phi_{\mathbf{1}}^{\mathbf{c}}(s)+\phi_{\mathbf{1}}^{\mathbf{c}}(t) = \phi_{\mathbf{a}}^{\mathbf{c}}(\phi_{\mathbf{1}}^{\mathbf{a}}(s)) + \phi_{\mathbf{b}}^{\mathbf{c}}(\phi_{\mathbf{1}}^{\mathbf{b}}(t)) = 0.
\end{equation*}
By the definition of $\lvert\cdot\rvert_\infty$ on $\mathcal{V}_{\mathbf{1}}$, we deduce that
\begin{equation}
\label{eq:ultrametric-triangle-inequality}
\begin{split}
\lvert s+t\rvert_\infty
&\leq \Vert\mathbf{c}-\mathbf{1}\Vert_\infty
\leq \max\{\lvert s\rvert_\infty,\lvert t\rvert_\infty\}
\leq \lvert s\rvert_\infty+\lvert t\rvert_\infty.
\end{split}
\end{equation}
Thus, the triangle inequality in (c) holds. Together with properties (a) and (b), this shows that $\lvert\cdot\rvert_\infty$ is a norm on the $\mathbb{F}$-vector space $\mathcal{V}_{\mathbf{1}}$, completing the proof.
\end{proof}

\begin{corollary}
\label{cor:ultrametric-property}
The function $\lvert\cdot\rvert_\infty:\mathcal{V}_{\mathbf{1}}\to\mathbb{R}_{\geq 0}$ defined in~\eqref{eq:ultrametric-norm} satisfies the following ultrametric property: for all $s, t \in \mathcal{V}_{\mathbf{1}}$, one has
\begin{equation*}
\lvert s + t \rvert_\infty \leq \max\{\lvert s \rvert_\infty,\lvert t \rvert_\infty\}.  
\end{equation*}
In particular, the equality holds if $\lvert s \rvert_\infty \neq \lvert t \rvert_\infty$.
\end{corollary}
\begin{proof}
The inequality follows directly from~\eqref{eq:ultrametric-triangle-inequality}. In addition, suppose that $\lvert s\rvert_\infty\neq\lvert t\rvert_\infty$. Without loss of generality, assume that $\lvert s\rvert_\infty<\lvert t\rvert_\infty$. Then we have $\lvert s + t \rvert_\infty \leq \lvert t\rvert_\infty$. By the norm properties of $\lvert\cdot\rvert_\infty$, we observe that
\begin{equation*}
\begin{split}
\lvert t \rvert_\infty = \lvert (t + s) - s \rvert_\infty \leq \max \{ \lvert t + s \rvert_\infty, \lvert -s \rvert_\infty \} = \max \{ \lvert t + s \rvert_\infty, \lvert s \rvert_\infty \}.
\end{split}    
\end{equation*}
Since $\lvert s\rvert_\infty<\lvert t\rvert_\infty$, we deduce that $\lvert t \rvert_\infty \leq \lvert s + t \rvert_\infty \leq \lvert t \rvert_\infty$. Therefore, the equality holds.
\end{proof}

By Proposition~\ref{prop:ultrametric-norm}, the function $d_\infty:\mathcal{V}_{\mathbf{1}}\times\mathcal{V}_{\mathbf{1}}\to\mathbb{R}_{\geq 0}$ defined by $d_\infty(s,t)=\lvert s-t\rvert_\infty$ is a metric on $\mathcal{V}_{\mathbf{1}}$, making the pair $(\mathcal{V}_{\mathbf{1}}, d_\infty)$ a metric space. In addition, by Corollary~\ref{cor:ultrametric-property}, since $s-t=(s-u)+(u-t)$ for all $s,t,u\in\mathcal{V}_{\mathbf{1}}$, the following ultrametric property holds: $d_\infty(s,t)\leq\max\{d_\infty(s,u),d_\infty(u,t)\}$ for all $s,t,u\in\mathcal{V}_{\mathbf{1}}$.  

\begin{remark}
G\"{u}zel and Kaygun introduced a non-Archimedean metric on one-parameter persistent homology based on how homology classes merge~\cite{GuzelKaygun2022}. While their approach is closely related to ours, we focus on the death behavior of individual elements and extend the construction to multiparameter persistence modules.   
\end{remark}

\subsection{$p$-Norms on Persistence Modules over $\mathbb{N}^n$}
\label{Subsection: p-Norms on Persistence Modules}

The ultrametric $\lvert\cdot\rvert_\infty$ on $\mathcal{V}_{\mathbf{1}}$ records when an element vanishes along the diagonal direction but does not distinguish some death positions lying on the same $\ell^\infty$-sphere. For example,
\begin{equation*}
\Vert (2,2) - (1,1) \Vert_\infty = \Vert (1,2) - (1,1) \Vert_\infty = \Vert (2,1) - (1,1) \Vert_\infty.    
\end{equation*}


Based on this observation, we consider finite $p$-norms to distinguish some death patterns that the ultrametric norm cannot distinguish. In particular, the $p$-norm $\lvert\cdot\rvert_p$ ($p\in\mathbb{N}$) can be defined using the same element-transition-based framework as the ultrametric norm $\lvert\cdot\rvert_\infty$. Specifically, for any positive integer $p\in\mathbb{N}$, we define 
\begin{equation}
\label{eq:p-norm}
\lvert s\rvert_p = \min \{\, \Vert \mathbf{x} - \mathbf{1} \Vert_p \mid \mathbf{x}\in\mathbb{N}^n,\, \phi_{\mathbf{1}}^{\mathbf{x}}(s)=0 \,\}.
\end{equation}
By using the well-known Minkowski inequality and an approach similar to that used in Proposition~\ref{prop:ultrametric-norm}, we establish the norm properties of $\lvert\cdot\rvert_p$ ($p\in\mathbb{N}$).

\begin{proposition}
\label{prop:p-norm}
The function $\lvert\cdot\rvert_p:\mathcal{V}_{\mathbf{1}}\to\mathbb{R}_{\geq 0}$ defined in~\eqref{eq:p-norm} is a norm on $\mathcal{V}_{\mathbf{1}}$.
\end{proposition}
\begin{proof}
The proofs of properties (a) and (b) for $\lvert\cdot\rvert_p$ are identical to those in Proposition~\ref{prop:ultrametric-norm}. Therefore, it remains only to verify the triangle inequality in (c). For (c), let $s$ and $t$ be elements of $\mathcal{V}_{\mathbf{1}}$. Choose $\mathbf{a},\mathbf{b}\in\mathbb{N}^n$ such that $\phi_{\mathbf{1}}^{\mathbf{a}}(s)=0$ and $\phi_{\mathbf{1}}^{\mathbf{b}}(t)=0$, with $\lvert s\rvert_p=\Vert\mathbf{a}-\mathbf{1}\Vert_p$ and $\lvert t\rvert_p=\Vert\mathbf{b}-\mathbf{1}\Vert_p$. Since all entries in $\mathbf{a}$ and $\mathbf{b}$ are positive, we have $\mathbf{a} + \mathbf{b} - \mathbf{1} \in \mathbb{N}^n$ and $\mathbf{a}, \mathbf{b} \leq \mathbf{a} + \mathbf{b} - \mathbf{1}$. Then, 
\begin{equation*}
\phi_{\mathbf{1}}^{\mathbf{a} + \mathbf{b}  - \mathbf{1}}(s) = (\phi_{\mathbf{a}}^{\mathbf{a} + \mathbf{b} - \mathbf{1}}\circ\phi_{\mathbf{1}}^{\mathbf{a}})(s) = 0 \quad \text{and} \quad \phi_{\mathbf{1}}^{\mathbf{a} + \mathbf{b} - \mathbf{1}}(t) = (\phi_{\mathbf{b}}^{\mathbf{a} + \mathbf{b} - \mathbf{1}}\circ\phi_{\mathbf{1}}^{\mathbf{b}})(t) = 0.   
\end{equation*}
By the definition of $\lvert\cdot\rvert_p$ and the Minkowski inequality, we obtain
\begin{equation*}
\lvert s+t\rvert_p
\leq \Vert(\mathbf{a}+\mathbf{b}-\mathbf{1})-\mathbf{1}\Vert_p
\leq \Vert\mathbf{a}-\mathbf{1}\Vert_p+\Vert\mathbf{b}-\mathbf{1}\Vert_p
= \lvert s\rvert_p+\lvert t\rvert_p.
\end{equation*}
Thus, the triangle inequality holds, and hence $\lvert\cdot\rvert_p$ defines a norm on $\mathcal{V}_{\mathbf{1}}$.
\end{proof}

\subsection{Norms on Arbitrary $\mathcal{V}_{\mathbf{a}}$}
\label{Subsection: Norms on Arbitrary Va}
More generally, by combining the quotient module structure with the previously defined norm $\lvert\cdot\rvert_p$ ($p\in\mathbb{N}$ or $p=\infty$), we can extend the norm to arbitrary $\mathcal{V}_{\mathbf{a}}$ while taking into account elements originating from $\mathcal{V}_{\mathbf{b}}$ via the linear maps $\phi_{\mathbf{b}}^{\mathbf{a}}$, where $\mathbf{b}\leq\mathbf{a}$.

\begin{proposition}
Let $\mathcal{V}:(\mathbb{N}^n,\leq)\to\mathbf{Vect}_{\mathbb{F}}$ be a persistence module, let $\mathbf{a}\in\mathbb{N}^n$, and let $W$ be a subspace of $\mathcal{V}_{\mathbf{a}}$. Then the following rules define a submodule $\widehat{W}$ of $\mathcal{V}$:
\begin{itemize}
    \item[\rm (a)] $\widehat{W}_{\mathbf{b}}=0$ for every $\mathbf{b}\in\mathbb{N}^n$ with $\mathbf{a}\nleq\mathbf{b}$;
    \item[\rm (b)] $\widehat{W}_{\mathbf{b}}=\phi_{\mathbf{a}}^{\mathbf{b}}(W)$ for every $\mathbf{b}\in\mathbb{N}^n$ with $\mathbf{a}\leq\mathbf{b}$;
    \item[\rm (c)] $(\phi_{\widehat{W}})_{\mathbf{b}}^{\mathbf{c}}=0$ for all $\mathbf{b},\mathbf{c}\in\mathbb{N}^n$ with $\mathbf{a}\nleq\mathbf{b}$ and $\mathbf{b}\leq\mathbf{c}$;
    \item[\rm (d)] $(\phi_{\widehat{W}})_{\mathbf{b}}^{\mathbf{c}}(s)=\phi_{\mathbf{b}}^{\mathbf{c}}(s)$ for every $s\in\widehat{W}_{\mathbf{b}}$ and all $\mathbf{b},\mathbf{c}\in\mathbb{N}^n$ with $\mathbf{a}\leq\mathbf{b}\leq\mathbf{c}$.
\end{itemize}
\end{proposition}
\begin{proof}
Clearly, $\widehat{W}_\mathbf{x}$ is a subspace of $\mathcal{V}_\mathbf{x}$ for every $\mathbf{x} \in \mathbb{N}^n$. We prove that $(\phi_{\widehat{W}})_{\mathbf{x}}^{\mathbf{x}}$ is the identity map and $(\phi_{\widehat{W}})_{\mathbf{x}}^{\mathbf{z}} = (\phi_{\widehat{W}})_{\mathbf{y}}^{\mathbf{z}} \circ (\phi_{\widehat{W}})_{\mathbf{x}}^{\mathbf{y}}$ for all $\mathbf{x}, \mathbf{y}, \mathbf{z} \in \mathbb{N}^n$ satisfying $\mathbf{x} \leq \mathbf{y} \leq \mathbf{z}$. Specifically, $(\phi_{\widehat{W}})_{\mathbf{x}}^{\mathbf{x}}=\operatorname{id}_{{\widehat{W}}_{\mathbf{x}}}$ for every $\mathbf{x}\in\mathbb{N}^n$, including the case ${\widehat{W}}_{\mathbf{x}}=0$. On the other hand, let $\mathbf{x}\leq\mathbf{y}\leq\mathbf{z}$ and $s\in{\widehat{W}}_{\mathbf{x}}$. If $\mathbf{a}\nleq\mathbf{x}$, then ${\widehat{W}}_{\mathbf{x}}=0$, and hence $(\phi_{{\widehat{W}}})_{\mathbf{x}}^{\mathbf{z}}(s) = 0 =((\phi_{{\widehat{W}}})_{\mathbf{y}}^{\mathbf{z}}\circ(\phi_{{\widehat{W}}})_{\mathbf{x}}^{\mathbf{y}})(s)$. Otherwise, $\mathbf{a}\leq\mathbf{x}\leq\mathbf{y}\leq\mathbf{z}$, and we have $((\phi_{{\widehat{W}}})_{\mathbf{y}}^{\mathbf{z}}\circ(\phi_{{\widehat{W}}})_{\mathbf{x}}^{\mathbf{y}})(s) =\phi_{\mathbf{y}}^{\mathbf{z}}(\phi_{\mathbf{x}}^{\mathbf{y}}(s)) =\phi_{\mathbf{x}}^{\mathbf{z}}(s) =(\phi_{{\widehat{W}}})_{\mathbf{x}}^{\mathbf{z}}(s)$.
\end{proof}

By combining the quotient module construction with the previously defined $p$-norm, we can define a pseudonorm $\lvert \cdot \rvert_p^\Omega$ on each vector space $\mathcal{V}_{\mathbf{a}}$ of a persistence module $\mathcal{V}$ over $\mathbb{N}^n$. Specifically, for all $s,t\in\mathcal{V}_{\mathbf{a}}$, it satisfies the following properties: (a) $\lvert 0\rvert_p^\Omega=0$; (b) $\lvert s\rvert_p^\Omega=\lvert -s\rvert_p^\Omega$; and (c) $\lvert s+t\rvert_p^\Omega\leq\lvert s\rvert_p^\Omega+\lvert t\rvert_p^\Omega$. The validity of these properties follows directly from the proof of the previously established norm properties.
  
\begin{definition}
Let $\mathcal{V}:(\mathbb{N}^n,\leq)\to\mathbf{Vect}_{\mathbb{F}}$ be a persistence module, and let $\Omega=\{W_{\mathbf{x}}\}_{\mathbf{x}\in\mathbb{N}^n}$ be a family of subspaces, where $W_{\mathbf{x}}$ is a subspace of $\mathcal{V}_{\mathbf{x}}$ for every $\mathbf{x}\in\mathbb{N}^n$. Let $p\in\mathbb{N}$ or $p=\infty$. For every $s\in\mathcal{V}_{\mathbf{a}}$ with $\mathbf{a}\in\mathbb{N}^n$, we define
\begin{equation*}
\lvert s\rvert_p^\Omega = \min\{\,\Vert\mathbf{x}-\mathbf{a}\Vert_p \mid \mathbf{x}\in\mathbb{N}^n, \mathbf{a} \leq \mathbf{x},\, (\phi_{\mathcal{V}/\widehat{W_{\mathbf{a}}}})_{\mathbf{a}}^{\mathbf{x}}([s])=0
\,\},
\end{equation*}
where $[s]$ denotes the equivalence class of $s \in \mathcal{V}_{\mathbf{a}}$ in $\mathcal{V}_{\mathbf{a}}/W_{\mathbf{a}}$.
\end{definition}
 
The pseudonorm $\lvert\cdot\rvert_p^\Omega$ depends on the choice of $\Omega$, motivated by a preliminary approach to cellular sheaves on posets in~\cite{Hu_PhD_Dissertation}, where subspaces are constructed from global and local sections. By tracking individual elements and their vanishing distances, this framework offers a potential approach to birth--death analysis without relying on module decompositions. However, further theoretical, computational, and geometric investigations are needed. Thus, this paper focuses on the norm construction on $\mathcal{V}_{\mathbf{1}}$, leaving a comprehensive study of the quotient-based framework for future work.
 
\subsection{Morphology-Based Multiparameter Persistence on Digital Images}
\label{Morphology-Based Multiparameter Persistence on Digital Images}

\begin{figure}
\centering
\includegraphics[width=0.9\textwidth]{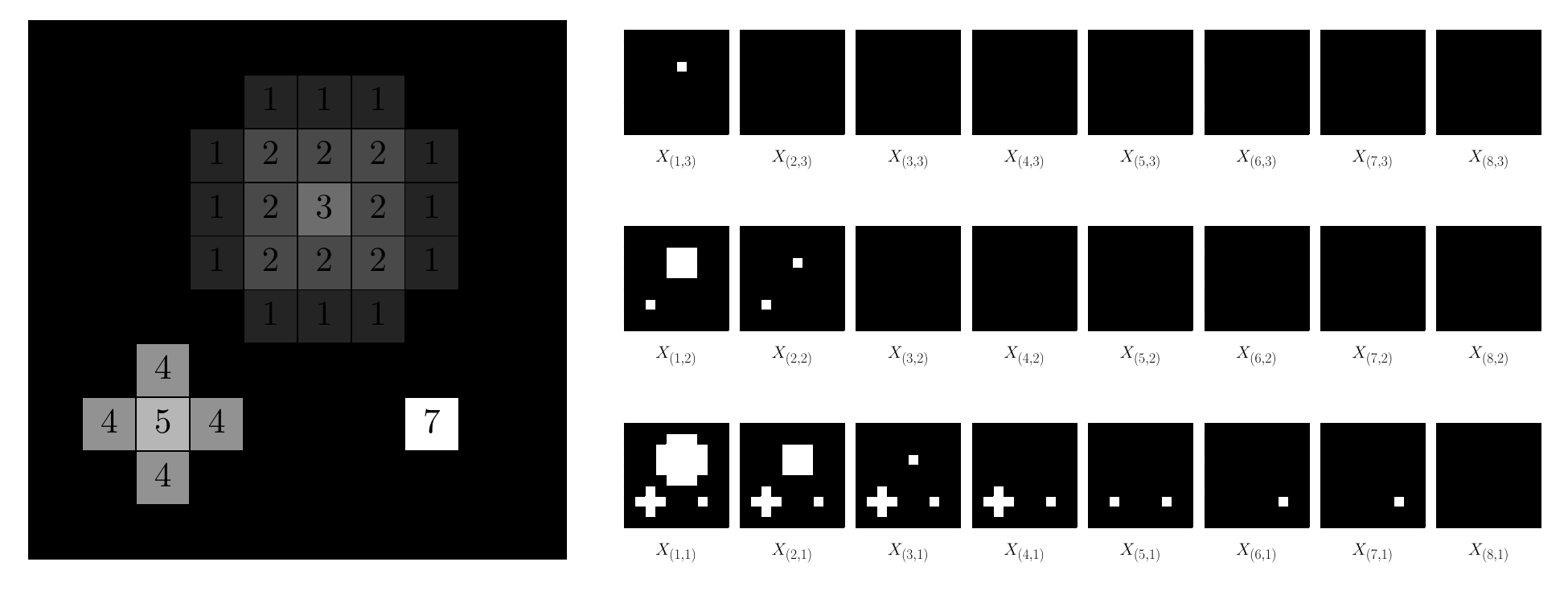}
\Description{The left panel shows the same 10-by-10 grayscale image as in Figure 1, with pixel intensities ranging from 0 to 7. The right panel illustrates a $2$-parameter filtration of binary images arranged in three rows. From bottom to top, the rows correspond to the original image, one morphological erosion, and two successive morphological erosions using the same five-pixel cross-shaped structuring element. Moving horizontally corresponds to increasing pixel-intensity thresholds.}
\caption{(Left) The $10 \times 10$ grayscale image in Fig.~\ref{Fig1}.(Right) The bifiltration of black pixels induced by sublevel sets (horizontal) and successive morphological erosions (vertical, 0--2 iterations) using the five-pixel cross-shaped structuring element $B = \{\mathbf{0}, \pm\mathbf{e}_1, \pm\mathbf{e}_2\}$, where $\mathbf{0}=(0,0)$, $\mathbf{e}_1=(1,0)$, and $\mathbf{e}_2=(0,1)$.}  \label{Fig2}
\end{figure}

Fig.~\ref{Fig2} illustrates a bifiltration of the grayscale image shown in Fig.~\ref{Fig1}. Specifically, the three rows, from top to bottom, show the sublevel-set filtrations of the images obtained after two erosions, one erosion, and no erosion, respectively, using the same five-pixel cross-shaped structuring element. This gives rise to the following bifiltration of topological spaces corresponding to black-pixel regions:
\begin{equation*}
\xymatrixcolsep{2pc}
\xymatrix{
X_{(1,3)} \ar[r] & X_{(2,3)} \ar[r] & \cdots \ar[r] & X_{(8,3)}\\
X_{(1,2)} \ar[r] \ar[u] & X_{(2,2)} \ar[u] \ar[r] & \cdots \ar[r] & X_{(8,2)} \ar[u]\\
X_{(1,1)} \ar[r] \ar[u] & X_{(2,1)} \ar[u] \ar[r] & \cdots \ar[r] & X_{(8,1)} \ar[u]
}
\end{equation*}
where the arrows denote inclusion maps between the corresponding topological spaces. In particular, for $q=0,1$, this bifiltration induces a persistence module consisting of homology groups $H_q(X_{(i,j)})$ and $\mathbb{F}$-linear maps
\begin{equation*}
\xymatrixcolsep{5pc}
\xymatrix{
H_q(X_{(i,j+1)})
\ar[r]^{\phi_{(i,j+1)}^{(i+1,j+1)}}
&
H_q(X_{(i+1,j+1)})\\
H_q(X_{(i,j)})
\ar[u]^{\phi_{(i,j)}^{(i,j+1)}}
\ar[r]_{\phi_{(i,j)}^{(i+1,j)}}
&
H_q(X_{(i+1,j)})
\ar[u]_{\phi_{(i+1,j)}^{(i+1,j+1)}}
}
\end{equation*}
where $1\leq i,k\leq 8$, $1\leq j,\ell\leq 3$, and $(i,j)\leq(k,\ell)$. The corresponding $2$-parameter persistence module is defined by the homology groups and induced linear maps shown in the diagram, with zero vector spaces assigned to all remaining indices.

Note that the binarized image at filtration value $0$ in Fig.~\ref{Fig1} corresponds exactly to $X_{(1,1)}$ in Fig.~\ref{Fig2}. Based on the resulting $2$-parameter persistent homology and the norm $\lvert\cdot\rvert_2:H_1(X_{(1,1)})\to\mathbb{R}_{\geq 0}$ defined in Section~\ref{Subsection: p-Norms on Persistence Modules}, the persistence of the three hole structures can be quantified from a different perspective. Specifically, the smallest hole, occupying only one pixel with the highest intensity value of $7$, has norm value $1$, since its homology class vanishes under the map $\phi_{(1,1)}^{(1,2)}$. The medium-sized and largest holes have norm values $2$ and $\sqrt{5}$, respectively. Notably, the largest hole has a persistence length of $3$ along the erosion-based filtration alone, whereas its $2$-parameter norm is $\sqrt{5}$. These results illustrate how the proposed norm integrates pixel-intensity and geometric information, particularly the sizes of local structures, suggesting its potential as a tool for analyzing morphology-based multiparameter persistence.

\begin{figure}
    \centering
    \includegraphics[width=\textwidth]{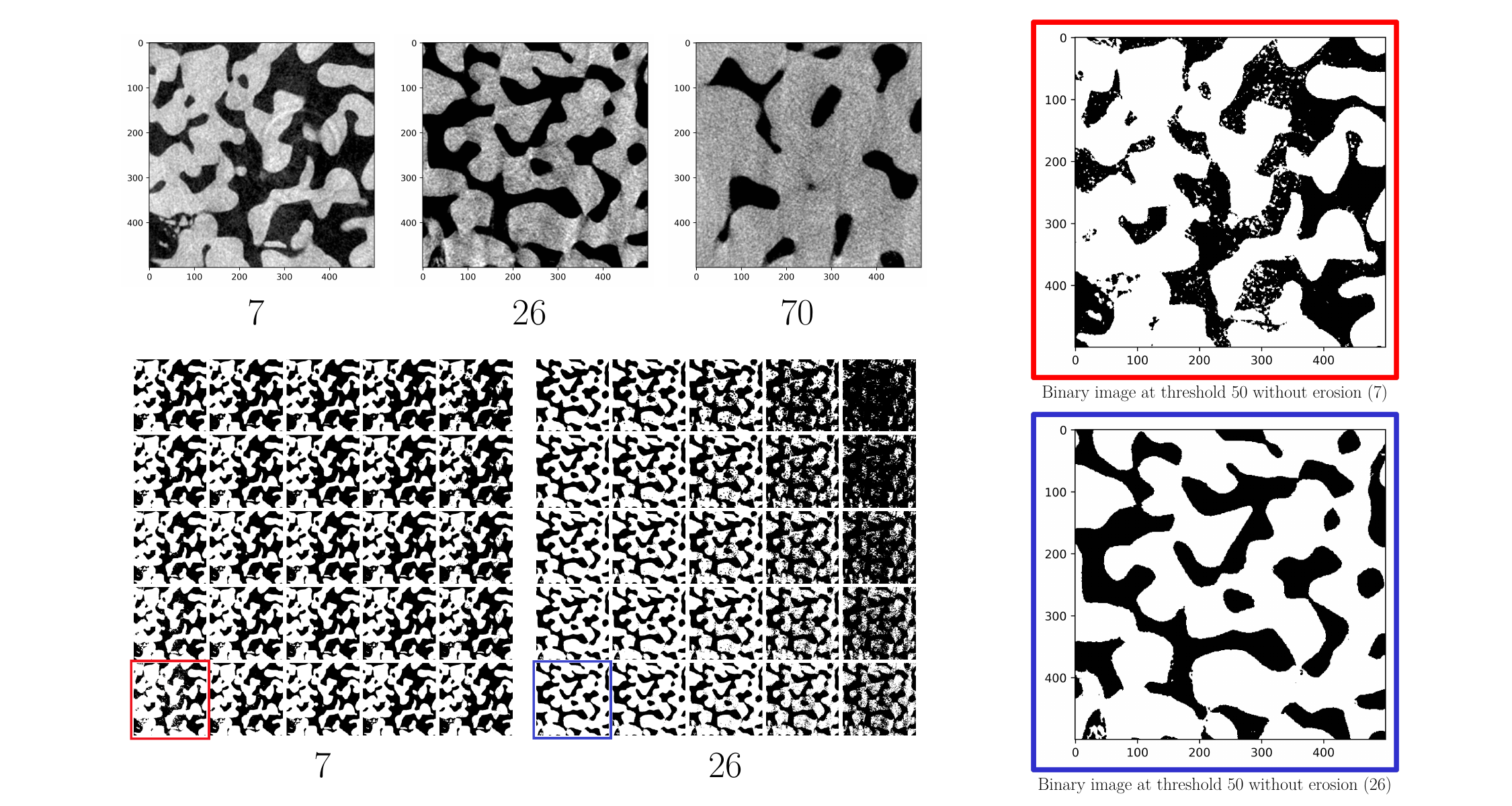}
    \caption{Representative grayscale micro-CT images of firn samples at depths of 7, 26, and 70 m (top, from left to right). Light and dark regions represent ice and pore spaces, respectively. The bottom panels show morphological bifiltrations at 7 and 26 m, with increasing horizontal intensity thresholds ($50, 75, 100, 125, 150$) and successive erosions using a cross-shaped structuring element vertically. In particular, the binary images at threshold $50$ (i.e., $X_{(1,1)}$) are highlighted.}
    \label{Fig3}
\end{figure}

\subsection{Firn Data Analysis}
\label{Subsection: Firn Data Analysis}

\begin{figure}
    \centering
    \includegraphics[width=\textwidth]{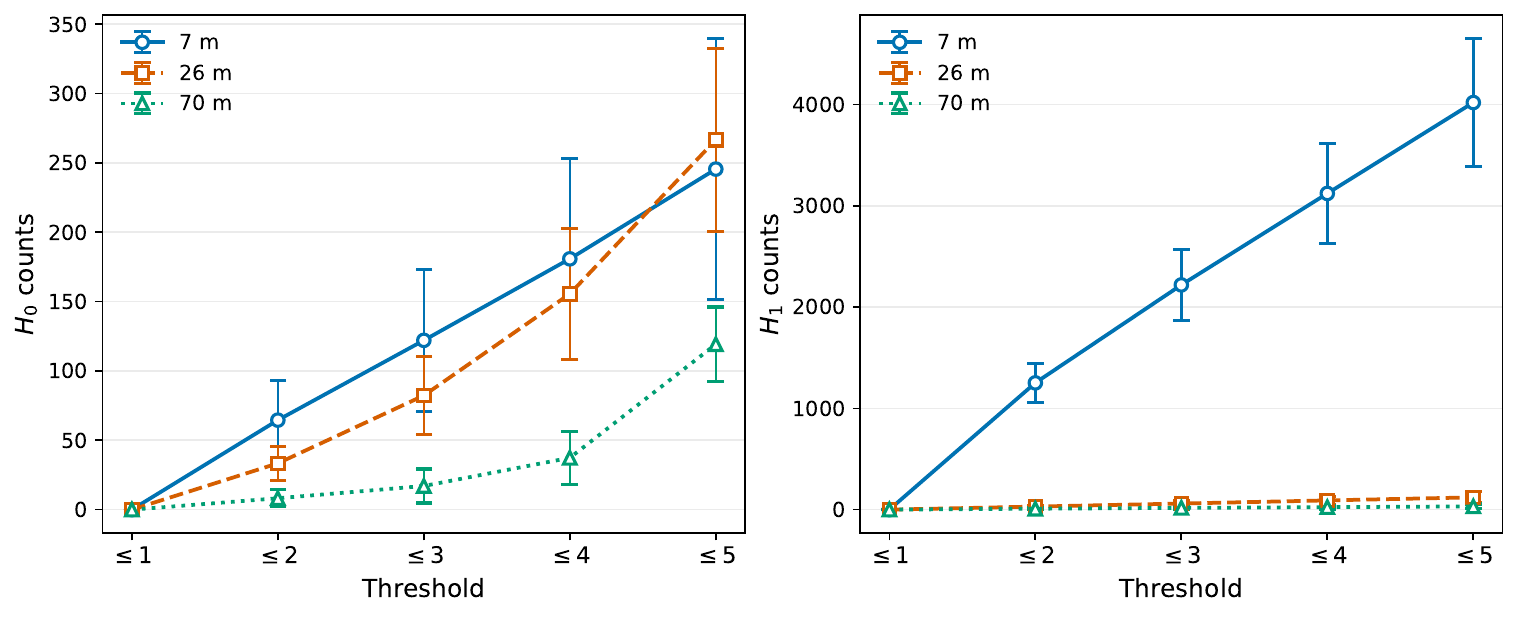}
    \caption{Comparison of the numbers of $H_0$ (left) and $H_1$ (right) topological features in firn samples at depths of 7, 26, and 70 m, classified by their ultrametric norms ($p=\infty$). The curves show the mean upper bound numbers of features with norms less than or equal to the indicated thresholds, with error bars representing standard deviations. Different colors, line styles, and markers distinguish the three depths.}
    \label{Fig4}
\end{figure}

Firn is an intermediate material between snow and glacial ice, formed through the gradual compaction and densification of accumulated snow in polar regions. In this study, we analyze X-ray micro-computed tomography (micro-CT) images of firn samples obtained from the North Greenland Eemian Ice Drilling (NEEM) 2009 S2 firn core \cite{Keegan2026FirnMicrostructure}. Firn layers at different depths exhibit distinct microstructural characteristics. Shallow firn consists of loosely bonded ice grains surrounded by relatively large and interconnected pore spaces. At intermediate depths, compaction and sintering increase ice grain size, strengthen intergranular bonds, and narrow pore throats. In deeper firn, the ice matrix becomes increasingly dominant, while the remaining pore spaces are smaller and more constricted. These variations in geometric structure and connectivity provide a natural setting to investigate the potential of morphological multiparameter persistent homology to characterize the topological features of firn microstructures across depths. Fig.~\ref{Fig3} illustrates the morphological bifiltrations at
$7$ and $26$-m depth, whose microstructures are less visually distinguishable than those at $70$ m, to examine whether the proposed approach can capture subtle geometric differences.

To demonstrate the application of the proposed ultrametric norm $|\cdot|_\infty$ on $H_q(X_{(1,1)})$ ($q = 0, 1$), we construct morphological bifiltrations from firn micro-CT images at depths of $7$, $26$, and $70$ m. For each image, we compute the numbers of $H_0$ and $H_1$ topological features whose ultrametric
norms are less than or equal to thresholds ranging from $1$ to $5$. Fig.~\ref{Fig4} presents the results for $H_0$ (left) and $H_1$ (right). The horizontal axis indicates the norm thresholds, while the vertical axis represents the number of topological features whose ultrametric norms are less than or equal to the corresponding thresholds ($\leq i$). The curves correspond to depths of $7$, $26$, and $70$ m, as distinguished by different colors, line styles, and markers. Each point represents the mean count, with error bars indicating the standard deviation. Persistent homology computations were performed using the GUDHI library \cite{gudhi:CubicalComplex,gudhi:urm}.

Fig.~\ref{Fig4} reveals distinct topological differences among the $7$, $26$, and $70$ m firn layers, even though the 7 and 26 m microstructures are difficult to distinguish visually (Fig.~\ref{Fig3}). In particular, by the ultrametric property of $|\cdot|_\infty$ (see \eqref{eq:ultrametric-triangle-inequality}), the curves for both $H_0$ and $H_1$ are necessarily monotonically increasing with respect to the norm threshold. For $H_0$, each depth produces a distinct curve. The 70 m layer consistently has the lowest counts across all thresholds, while the 7 and 26 m curves lie closer together. The 7 m layer has higher mean counts at most thresholds, and the 26 m layer surpasses it only at the highest threshold. This pattern likely reflects the similar average size of the distinct ice-matrix components in the two shallower layers. In contrast, the ice matrix at 70 m is well connected, and its thicker ice regions tend to separate black connected components, yielding larger ultrametric norms. For $H_1$, the $7$ m layer exhibits substantially higher counts than the other layers, likely reflecting its less connected ice matrix and the greater pore space between ice grains. As illustrated in Fig.~\ref{Fig3}, numerous small white regions within apparent pore spaces at the initial threshold of 50 give rise to $H_1$ features that are readily eliminated by erosion, resulting in smaller ultrametric norms. Together, these results suggest that the distribution of topological features across norm thresholds can identify characteristics unique to firn layers at different depths, even where microstructures appear visually similar. 


\section{Discussion}
\label{sec:discussion}

The norm construction is closely related to standard noise systems~\cite{ScolamieroEtAl2017} and shift amplitudes~\cite{GiuntiNolanOtterWaas2024}. In particular, the standard noise system in the direction of a cone is defined through the vanishing of individual elements under shifts of a prescribed size. Let $\langle s\rangle$ denote the cyclic persistence submodule generated by $s\in\mathcal{V}_{\mathbf{1}}$, and let $\sigma_p$ denote the discrete analogue of the shift amplitude with shifts in $\mathbb{Z}_{\geq 0}^n$ and the parameter-space $\ell^p$-norm. Then
\begin{equation*}
\lvert s\rvert_p=\sigma_p(\langle s\rangle),
\end{equation*}
since a shift annihilates the generator $s$ if and only if all structure maps of $\langle s\rangle$ corresponding to that shift are zero. Our construction thus provides an element-wise interpretation of shift amplitudes, inducing a metric on a vector space within the persistence module.

From the viewpoint of multigraded algebra, the death degrees discussed in~\cite{HarringtonEtAl2019} also provide a direct interpretation of the norm. Regarding $\mathcal{V}$ as a multigraded module over $R=\mathbb{F}[t_1,\ldots,t_n]$, let $t^{\mathbf{u}_1},\ldots,t^{\mathbf{u}_k}$ be the minimal monomial generators of $\operatorname{Ann}_R(s)$. Then $\lvert s\rvert_p=\min_{1\leq i\leq k}\Vert\mathbf{u}_i\Vert_p$. This expresses the norm in terms of the nearest minimal death degree relative to the initial degree. In addition, for any nonnegative integer $r$, the closed ball $\{s\in\mathcal{V}_{\mathbf{1}}\mid\lvert s\rvert_\infty\leq r\}$ equals $\ker\phi_{\mathbf{1}}^{\mathbf{1}+r\mathbf{1}}$, whose dimension is determined by the rank invariant.

Unlike the $p$-norms of bar lifetimes in~\cite{SkrabaTurner2020,AgerbergEtAl2025} and the $\ell^p$-distances between multiparameter persistence modules in~\cite{BjerkevikLesnick2021}, our norms measure vanishing distances of individual elements within a module. Multiparameter persistence landscapes~\cite{Vipond2020} likewise use parameter-space $\ell^p$-balls, but summarize persistence through ranks rather than the vanishing behavior of specified elements. These connections suggest a bridge between existing persistence-theoretic constructions and the geometric interpretation of element-wise norms in morphological filtrations.

\section{Conclusion}

In this paper, we introduced a family of norms on vector spaces of multiparameter persistence modules to characterize the death of homological elements. In particular, we established an ultrametric norm and extended the construction to $p$-norms. We further demonstrated their application to morphological bifiltrations constructed from digital images. Experiments on firn micro-CT images revealed differences in the distributions of topological features across depths, illustrating the potential of the proposed framework for characterizing image microstructures. 

Future work includes investigating the information captured by finite $p$-norms in relation to rank invariants, studying the quotient-based pseudonorms in Section~\ref{Subsection: Norms on Arbitrary Va}, and examining their relationship with the more general framework of amplitudes, noise systems, and contour-induced distances~\cite{GiuntiNolanOtterWaas2024,ScolamieroEtAl2017,AgerbergChacholskiKapatsori2026}. We also aim to establish stability under perturbations of morphological filtrations and to develop efficient algorithms for computing these norms and their associated summaries.

\begin{credits}
\subsubsection{\ackname} This work was supported by the National Science and Technology Council (NSTC), Taiwan, under Grant No. NSTC 115-2115-M-390-001-MY2, and the U.S. National Science Foundation (NSF) under Grant No. 2024163 (Keegan). 

\subsubsection{Use of Generative AI}
Generative AI (ChatGPT, OpenAI, GPT-5.6) was used to assist with language editing, mathematical expressions, error checking, and refinement of statistical visualizations. All mathematical and scientific content, including the core algorithms and code, was developed and verified by the authors. 

\subsubsection{\discintname}
The authors declare no conflicts of interest.
\end{credits}
%
%
%
\bibliographystyle{splncs04}
\bibliography{mybibliography} 
%

\end{document}